\documentclass[11pt,letterpaper]{article}
\usepackage[T1]{fontenc}
\usepackage[utf8]{inputenc}
\usepackage[english]{babel}
\usepackage{lmodern}
\usepackage[margin=1in]{geometry}
\usepackage{amsmath,amssymb,amsthm,mathtools}
\usepackage{microtype}
\usepackage{enumitem}
\usepackage{booktabs}
\usepackage[title,titletoc]{appendix}
\usepackage{tikz}
\usetikzlibrary{arrows.meta,positioning}
\usepackage[hidelinks,unicode,bookmarksnumbered]{hyperref}
\usepackage{bookmark}
\usepackage{xcolor}

\newtheorem{theorem}{Theorem}[section]
\newtheorem{lemma}[theorem]{Lemma}
\newtheorem{proposition}[theorem]{Proposition}
\newtheorem{corollary}[theorem]{Corollary}
\theoremstyle{definition}
\newtheorem{example}[theorem]{Example}
\theoremstyle{remark}
\newtheorem{remark}[theorem]{Remark}
\numberwithin{equation}{section}

\setlist[enumerate]{label=\textup{(\roman*)},font=\upshape,leftmargin=2.1em,itemsep=2pt}
\newcommand{\parhead}[1]{\par\smallskip\noindent\textit{#1.}\enspace}
\newcommand{\question}[1]{\par\smallskip\noindent\textit{#1}\enspace}
\colorlet{deep}{blue!70!black}
\colorlet{rust}{red!70!black}
\colorlet{sea}{green!50!black}
\colorlet{slate}{gray!60!black}
\colorlet{tint}{gray!10}

\newcommand{\C}{\mathcal C}
\newcommand{\D}{\mathcal D}
\newcommand{\ct}{\mathcal C_\theta}
\newcommand{\EF}{\mathrm{EF}h\mathrm{X}}
\newcommand{\pos}[1]{(#1)_+}
\newcommand{\ceil}[1]{\left\lceil #1\right\rceil}
\newcommand{\floor}[1]{\left\lfloor #1\right\rfloor}
\newcommand{\rev}[1]{\overline{#1}}
\newcommand{\word}[1]{\mathtt{#1}}
\newcommand{\doi}[1]{\href{https://doi.org/#1}{\nolinkurl{#1}}}

\hypersetup{pdftitle={Beyond Borda: Universal Fairness in Sequential Drafts},pdfauthor={Marcin Anholcer, Maciej Bartkowiak, Bartłomiej Bosek, Jarosław Grytczuk},pdfkeywords={fair division, drafts, picking sequences, EFX, Borda scores, snake draft}}

\begin{document}
\begin{center}
{\LARGE\bfseries Beyond Borda\\[2pt] Universal Fairness in Sequential Drafts\par}
\medskip
{\small\itshape 28 December 2026\par}
\bigskip\medskip
\begin{tabular}{@{}c@{}}
{\large Marcin Anholcer}\\
{\small Institute of Informatics and Quantitative Economics, Pozna\'n University of Economics and Business,}\\
{\small Pozna\'n, Poland, \texttt{marcin.anholcer@ue.poznan.pl}}\\[6pt]
{\large Maciej Bartkowiak}\\
{\small Doctoral School, Pozna\'n University of Economics and Business,}\\
{\small Pozna\'n, Poland, \texttt{maciej.bartkowiak@ue.poznan.pl}}\\[6pt]
{\large Bart\l omiej Bosek}\\
{\small Institute of Theoretical Computer Science, Faculty of Mathematics and Computer Science,}\\
{\small Jagiellonian University, Krak\'ow, Poland, \texttt{bartlomiej.bosek@uj.edu.pl}}\\[6pt]
{\large Jaros\l aw Grytczuk}\\
{\small Faculty of Mathematics and Information Science, Warsaw University of Technology,}\\
{\small Warsaw, Poland, \texttt{jaroslaw.grytczuk@pw.edu.pl}}
\end{tabular}
\end{center}

\begin{quote}
\small
\textbf{Abstract.} A draft is universal if sincere picking guarantees envy-freeness up to any good for every admissible profile. How much does the designer need to know about the scores attached to ranks? If consecutive gaps weakly increase towards the bottom, one snake draft works for every such rule at length $2n$. If the gaps weakly decrease and the bottom score is zero, the snake works only for multiples of standard Borda. Yet a sufficiently large power of standard Borda restores feasibility with a different order.

Two agents' turns define a walk. Monotone gaps reduce the worst comparison to a prefix or suffix of its heights, which gives linear-time tests for whole classes of rules. We use them to classify complete-graph lengths between the two usual Borda normalisations and to find optimal orders of rounds. With only a bound on the ratio of best to worst value, the existence of arbitrarily long drafts is governed by circular colourings.

\medskip
\textbf{Funding:} This research was funded by the National Science Centre, Poland (grant number: 2023/51/B/HS4/00829).

\textbf{Key words:} fair division; drafts; picking sequences; envy-freeness up to any item; robust mechanism design; snake draft; round robin; comparison graphs
\end{quote}

\section{Introduction}\label{sec:intro}
Three agents have six goods to divide. The good of rank $r$ scores $(6-r)^p$. At $p=1$ the snake $\word{123321}$ guarantees envy-freeness up to any good (EFX) for every profile. At $p=2$ no order does. At $p=3$ fairness returns with $\word{123333}$. Each singleton now covers the three best goods that can remain in the last bundle. For the first picker the decisive comparison changes from $25<16+9+4$ to $125>64+27+8$.

This example asks what can be done when the scoring rule is known. A designer who knows only the shape of the scores faces a different question. Can a \emph{single} order work for all such rules, even if agents choose their rules independently? For example, on five agents the order $\word{1234554}$ works for the square roots of positive Borda scores. The last agent receives at least $\sqrt3+\sqrt2>\sqrt7$. For positive Borda itself $3+2<7$, and in fact no order of seven goods works. At nine and ten goods every universal positive-Borda order survives every increasing concave transformation vanishing at zero.

\parhead{What changes at Borda}
The companion papers \cite{FD,FL} give rank $r$ the positive Borda score $m+1-r$. Standard Borda gives it $m-r$. The common shift matters when the compared bundles have different sizes. The other choice concerns the gaps. A rule is \emph{concave} if the gaps weakly increase towards the bottom and \emph{convex} if they weakly decrease. The rules with constant gaps lie in both classes.

Write $s_1\ge\cdots\ge s_m\ge0$ for the scores in rank order, best first. For $\theta\ge0$ consider
\begin{equation}\label{eq:cone}
 \ct=\{s:0\le d_1\le\cdots\le d_{m-1},\quad s_m\ge\theta d_{m-1}\},
 \qquad d_r=s_r-s_{r+1}.
\end{equation}
A flat final gap then forces a constant vector. For $m\le1$ there is no restriction except nonnegativity. The domain $\C_1$ consists of $s_r=f(m+1-r)$ for a nondecreasing concave function on the integer levels $0,\ldots,m$ with $f(0)=0$. The domain $\C_0$ includes standard Borda scores $m-1,\ldots,0$. Increasing $\theta$ shrinks the class. At $\theta>1$ it excludes positive Borda itself when $m\ge2$.

Section~\ref{sec:why} explains the reversal in the opening example. For nonzero convex scores ending in zero it classifies universal orders on $K_n$ from $n+2$ through $2n+1$ goods for $n\ge3$, and also at $2n+2$ for $n\ge4$. Section~\ref{sec:scans} turns to classes of rules and develops the walk and the two tests. Their applications on complete graphs separate length from order. For $n\ge4$, every length possible for positive Borda is possible throughout $\C_1$, although individual orders can fail. The distinction changes even the leading cost of long drafts made of rounds (Sections~\ref{sec:complete} and~\ref{sec:rounds}).

Finally we drop assumptions on the gaps. Section~\ref{sec:ratio} shows why a bound on the ratio alone leads to a graph colouring problem. Section~\ref{sec:other} asks what survives without additivity and what changes when the order can depend on the rankings.

\parhead{Related work}
EFX compares one bundle with every one-item deletion from another \cite{EFX}. The multi-item version includes EF2X \cite{EF2X}. Comparisons can be restricted to a graph \cite{local}. For ordinal information, stochastic dominance and the related matching order give guarantees uniform over consistent additive utilities \cite{ordinal,DD}. Segal-Halevi, Hassidim and Aziz \cite{DD} consider diminishing differences, with larger gaps at the top for goods. We study both directions of the gap inequalities. Our maximisation ranges over all rankings that can realise a given run of the draft, in addition to the uncertainty about scores.

Darmann and Klamler \cite{DK} study proportional Borda allocations. Prefix conditions occur in the analysis of picking sequences for weighted agents \cite{weighted}. Chernulich and Yenmez \cite{block} study block--snake drafts, which also appear in our constructions. For expected total welfare under independent uniform rankings, Jandhyala \cite{jandhyala} finds the optimal orders for Borda scores and for a family of concave and convex rank scores. For positive Borda, \cite{FD} gives the worst-case formula and complete-graph spectrum, and \cite{FL} studies long drafts and local comparisons. The two tests here handle uncertainty about the scores themselves.

\section{Orders, comparisons and attainable rankings}\label{sec:model}
A finite simple graph $G$ on $[n]$ specifies which agents compare. Each edge gives two directed comparisons, or \emph{arcs}. A word $W$ of length $m$ on $[n]$ fixes the order of play. Each agent picks her highest-ranked remaining good. Rankings are strict and refine ties in scores. All such refinements are allowed. We label a good by the turn on which it is taken, write $X_i$ for the set of turns of $i$, $b_i=|X_i|$, and $p_i(r)$ for her $r$th turn. Absent turns are explicitly excluded whenever an inequality requires them. For additive scores, an agent sums the scores of her goods. Write $c_\theta(t)=m-t+\theta$ and $B(t)=c_1(t)$.

For an integer $h\ge0$, the allocation is $\EF$ if for each arc $i\to j$ and every $Y\subseteq X_j$ of size $k=(b_j-h)_+$ we have $V_i(X_i)\ge V_i(Y)$. Here $(x)_+=\max(x,0)$. A zero-valued item may be removed. We call $h$ the \emph{budget}. EFX has $h=1$. The word is \emph{universal} for a domain and budget if this holds for every profile in the domain. The \emph{spectrum} $\sigma_{\mathcal V}(G)$ is the set of lengths of universal EFX words for domain $\mathcal V$, including zero. We use $\alpha(G)$ for the independence number. A menu, considered in Section~\ref{sec:other}, permits choosing a word after the profile is known.

\begin{lemma}[Attainable rankings {\cite[Lemma 2.1]{FD}}]\label{lem:attain}
A ranking for agent $i$ is attainable precisely when each of her own goods precedes in it every good taken at a later turn. The rankings of different agents can be chosen independently.
\end{lemma}
Indeed, every later good was available at an own turn. Conversely, an induction on turns realises any such choice of rankings. The \emph{chronological} ranking lists the goods in turn order. Starting from it, an agent may move to the top any good taken before her first pick, and her own goods keep their ranks. Many violations below arise in this way.

\section{Why Borda?}\label{sec:why}
The companion papers attach positive Borda scores to ranks. We now ask what happens when the gaps are not equal. Let $\D$ be the set of nonnegative vectors with $d_1\ge\cdots\ge d_{m-1}\ge0$. These are the scores with diminishing differences for goods \cite{DD}. As functions of the level $m-r$, vectors in $\C_0$ are concave and vectors in $\D$ are convex, and we use these words for the rules as well. A vector lies in both classes exactly when all gaps are equal, that is, when
\[
        s_r=\lambda(m-r)+\mu,\qquad \lambda,\mu\ge0 .
\]
This is standard Borda up to scale and a common baseline. One deletion is allowed throughout this section unless a budget is mentioned.

\subsection{What the snake needs}
\begin{theorem}[Half-sum test]\label{thm:half}
Let $n\ge2$, let $G$ have an edge and let all agents use the scores $s_1\ge\cdots\ge s_{2n}\ge0$. The snake $1\,2\cdots n\,n\cdots2\,1$ is universal if and only if
\begin{equation}\label{eq:half}
          \sum_{r=1}^{x-1}(d_r-d_{2n-r})\le s_{2n}
\end{equation}
for every agent $x$ with a neighbour $y<x$. Every concave rule satisfies this. A nonzero convex rule with $s_{2n}=0$ satisfies it only if it is a multiple of standard Borda.
\end{theorem}
\begin{proof}
Let $y<x$ be adjacent. Agent $y$ weakly prefers her first good to either good of $x$, since both were still available. Agent $x$ picks at turns $x$ and $2n+1-x$. Her goods are worth at least $s_x+s_{2n+1-x}$, and one surviving good of $y$ is worth at most $s_1$. Both bounds are attained when $x$ ranks the first good of $y$ on top and all other goods in chronological order. The condition is therefore $s_x+s_{2n+1-x}\ge s_1$. This is \eqref{eq:half}, because $s_1-s_x=\sum_{r<x}d_r$ and $s_{2n+1-x}=s_{2n}+\sum_{r<x}d_{2n-r}$.

If $r<x\le n$ then $r<2n-r$. Under a concave rule every summand is nonpositive. Under a convex rule every summand is nonnegative, so all of them vanish when $s_{2n}=0$. The summand $r=1$ gives $d_1=d_{2n-1}$, and monotonicity makes all gaps equal.
\end{proof}

The test weighs the top $x-1$ gaps against the bottom $x-1$ gaps. A positive bottom score is the excess that can be tolerated. Under standard Borda all the inequalities are equalities. Every agent's turns are worth exactly $s_1$ and there is nothing to spare. Positive Borda leaves a slack of one gap.

\subsection{When another order can succeed}\label{sec:fixed}
On a complete graph the snake is as good as any other order for a large class of rules. We state this for all lengths in the range that contains the first gap of the positive-Borda spectrum.
\begin{proposition}\label{prop:fixed}
Let $n+2\le m\le2n$ and fix a common nonincreasing vector $s$ with $s_1>s_2$ and $s_2+s_3>s_1$. Put $a=2n-m$. A universal word on $K_n$ exists if and only if
\begin{equation}\label{eq:fixed}
                 s_x+s_{m+a+1-x}\ge s_1\quad(a+2\le x\le n).
\end{equation}
One may take $1,\ldots,n,n,\ldots,a+1$. If one restricts attention to pairs and singletons, the condition on $s_2+s_3$ is unnecessary.
\end{proposition}
\begin{proof}
An empty agent fails against a pair. A triple would force a singleton, who can rank her own good first and two goods of the triple next. Thus there are $a$ singletons and $m-n$ pairs. A singleton starting after a pair could rank that pair's first good best while keeping her own rank, so the singletons go first. The first pair can match any later survivor. Each later pair at $x,y$ needs $s_x+s_y\ge s_1$ by lifting the first pair's first good. This also suffices since a pick at $t$ is worth at least $s_t$.

Assign turn $m$ to the first pair by exchanging second turns if needed. This improves the other pair. In the remaining interval $a+2,\ldots,m-1$, pair the worst rank with the best. If they had different partners, the old partner of the worst now receives a better companion, and the worst is protected. Repeat to obtain \eqref{eq:fixed}.
\end{proof}
For $s_x=m+1-x+c$, $c\ge-1$, the test reduces to $a\le1+c$ under the hypotheses. For $s_x=f(m+1-x)$ with concave $f$, the least favourable split of the fixed total is the most unequal one. Writing $q=m-n$, the criterion reduces to $f(2q-1)+f(2)\ge f(m)$, as in the opening example.

For convex rules with bottom score zero we can drop the restriction on $s_2+s_3$. The key is to ask whether anyone picks just once.

\begin{theorem}[Fixed convex scores with a zero bottom]\label{thm:boundary}
Let $n\ge3$, $m\ge n+2$ and let all agents on $K_n$ use the same nonzero convex vector with $s_m=0$.
\begin{enumerate}[label=(\roman*)]
\item Up to relabelling, there is only one possible universal word containing a singleton,
\[
  1\,2\,\cdots\,(n-1)\,n^{m-n+1}.
\]
It works exactly when
\begin{equation}\label{eq:singleton}
  s_t\ \ge\ \sum_{j=1}^{m-n}s_{t+j}\qquad (1\le t\le n-1).
\end{equation}
\item At $m=2n$ a universal word without a singleton exists exactly when $s$ is a multiple of standard Borda, and then only the snakes work. There is no such word at any other length up to $2n+1$, and none at $2n+2$ if $n\ge4$.
\end{enumerate}
\end{theorem}
\begin{proof}
(i) Convexity and the zero bottom imply $s_1>s_2$ and strict decrease while scores are positive. An empty agent loses to an owner of a pair or more. Every singleton must precede the first turn of every such owner, since otherwise she could rank that owner's first good above her own.

Suppose there is a singleton and at least two agents pick more than once. Let $b$ be the largest size and let the last agent to start have size $a$. The singleton can rank her own good first and the first $b-1$ goods of a largest bundle next. The last starter can rank an earlier multiple owner's first good on top and all other goods chronologically, preserving the ranks of her own turns. Thus
\begin{equation}\label{eq:squeeze}
  \sum_{j=2}^{b}s_j\ \le\ s_1\ \le\
  \sum_{j=n}^{n+a-1}s_j .
\end{equation}
In particular $s_n>0$. If $a<b$, the left sum strictly exceeds the right by termwise comparison. Hence $a=b$.

The average remaining gap $s_j/(m-j)$ is nonincreasing for $j<m$. Put $\lambda=s_n/(m-n)>0$. Cancel any overlap of the two sums. In the first sum the remaining terms have indices below $n$, and in the second they have indices at least $n$. Comparing both with the line $\lambda(m-j)$ gives
\[
 \sum_{j=2}^{b}s_j-\sum_{j=n}^{n+b-1}s_j
 \ \ge\ \lambda\bigl((n-1)b+1-m\bigr)\ \ge\ 0 ,
\]
where the last inequality uses the singleton. Equality is forced throughout. All other bundles have size $b$ and $s_2=\lambda(m-2)$, so monotonicity of the gaps gives $d_2=\cdots=d_{m-1}=\lambda$. For $b=2$ equality in \eqref{eq:squeeze} gives $s_1=s_2$. For $b\ge3$ the earlier owner can retain a second positive good alongside the top good, since only one score is zero. This contradicts the tight upper bound on the last starter's own value.

There is therefore just one multiple owner. A singleton at turn $t$ obtains rank $u\le t$ and every surviving good of the last agent is ranked below it. Use \eqref{eq:singleton} at $u$ for sufficiency. For necessity put the first $t$ goods in chronological order and the last agent's goods immediately after them. The last agent faces only singletons.

(ii) No agent is empty, so all bundles have at least two goods and $m\ge2n$. At $m=2n$ all agents have pairs. Proposition~\ref{prop:fixed} for pairs and Theorem~\ref{thm:half} force standard Borda. Each pair then has turn sum at most $m+1$, since its chronological value must cover the first good. The average is $m+1$, so all pairs are complementary and only snakes work.

Now take $m=2n+1$ with $n\ge3$ or $m=2n+2$ with $n\ge4$. An agent who does not start first can rank an earlier starter's first good on top without moving her own goods. So her chronological value is at least $s_1$, and this is also true of the first starter. Hence the $m$ scores add up to at least $ns_1$. In terms of the gaps,
\begin{equation}\label{eq:total}
  \sum_{q=1}^{m-1}(q-n)\,d_q\ \ge\ 0 .
\end{equation}
The gaps decrease while their weights increase, so any stretch of the sum satisfies $\sum_{q=a}^{b}(q-n)d_q\le(\frac{a+b}2-n)\sum_{q=a}^{b}d_q$. We show that each pattern makes $d_1$ too large.

\emph{Triples and pairs.} Let $i$ be the agent with the latest second pick, at turn $2n$ or later. Suppose first that another agent $x$ owns a triple. Agent $i$ can rank her first good on top, the first two goods of $x$ next and all others chronologically. Her remaining goods are worth at most $s_{2n}$ if $m=2n+1$, and at most $s_{2n}+s_{2n+1}$ if $m=2n+2$. Thus $d_1\ge s_3-s_{2n}$ or $d_1\ge s_3-s_{2n}-s_{2n+1}$, respectively. Here $s_3>0$, since otherwise \eqref{eq:total} fails. As $s_3$ is the sum of the $m-3$ gaps from $d_3$ on, monotonicity gives
\[
 d_1\ge\frac{2n-3}{2n-2}\,s_3\quad(m=2n+1),\qquad
 d_1\ge\frac{2n-4}{2n-1}\,s_3\quad(m=2n+2),\qquad
 d_2\ge\frac{s_3}{m-3}.
\]
By \eqref{eq:total}, $(n-1)d_1+(n-2)d_2\le(\frac{m+2}2-n)s_3$. At $m=2n+1$ this gives $2n^2-7n+4\le0$, which is false. At $m=2n+2$ it gives $(n-2)(2n-1)\le2(2n-1)$, so $n=4$ and equality holds everywhere. Then $s$ is a multiple of $(12,8,7,6,5,4,3,2,1,0)$, every agent has chronological value exactly $s_1$, and $i$ owns turns 8 and 9. In this scale her first good would be worth 9, which is not a score.

If $i$ owns the only triple, then $m=2n+1$ and $i$ has the last two turns. She starts by turn 2, since otherwise $s_{2n}\ge s_1-s_3=d_1+d_2$. The last starter $j$ therefore owns a pair, starts at turn $n$ or later and finishes before turn $2n$. She can rank the first good of $i$ on top and its second good immediately after her own second good. This requires $d_{p_j(2)}\ge s_1-s_{p_j(1)}\ge d_1+d_2$. Both are impossible.

\emph{A bundle of four.} Let $x$ own four goods and all others two, so $m=2n+2$. If all pairs finished before $x$ started, $x$ would have the last four turns, worth at most $\frac{3+2+1}{2n+1}s_1<s_1$ by convexity. So some pair owner $i$ picks again after $x$ has started. She can rank her first good, the first good of $x$, her second good and two more goods of $x$ on top, in this order. This requires $s_1+s_3\ge s_2+s_4+s_5$, or $d_1+d_3\ge s_5$. By \eqref{eq:total},
\[
 (n-1)d_1+(n-2)d_2+(n-3)d_3+(n-4)d_4\ \le\ 3s_5\ \le\ 3(d_1+d_3).
\]
Since $d_2\ge d_3$, we get $(n-4)(d_1+2d_3+d_4)\le0$. This is impossible for $n\ge5$. For $n=4$ equality holds everywhere. The gaps from $d_5$ on are equal and positive, so only good 10 is worthless, and the first starter owns the turns 1 and 10. She can rank three goods of $x$ right after her first, which requires $s_1\ge s_2+s_3+s_4$. But the other pairs need $s_1\le s_2+s_3$, a contradiction.
\end{proof}

The word in Theorem~\ref{thm:boundary}(i) also attains the best approximation of EFX that can be guaranteed from rankings alone for arbitrary additive values, namely $1/(m-n)$ \cite[Section 2]{ordinalefx}. The next example shows that the condition $n\ge4$ at length $2n+2$ is needed.

\begin{example}\label{ex:beyond}
On $K_3$ standard Borda admits no order of more than six goods (Theorem~\ref{thm:standard}). Give the best of eight goods one extra point, so that $s=(8,6,5,4,3,2,1,0)$. This rule is convex, and $\word{12312333}$ is universal. The third agent receives at least $5+2+1=8$ and the second at least $6+3=9$, enough against a single good. It remains to compare the pairs with the three goods that the third agent keeps. Agents 1 and 2 both pick before her first turn and again before her second. For either observer, move the first target just below her first good. This is feasible and can only worsen the comparison. Her ranks now satisfy $u\le2$ and $u+2\le v\le5$. The three targets are worth at most $s_{u+1}+s_{v+1}+s_{v+2}$. Since $s_{v+1}+s_{v+2}-s_v=5-v$, the hardest case is $v=u+2$. At $u=1,2$ the comparisons are $8+5=6+4+3$ and $6+4=5+3+2$.
\end{example}

\parhead{When the length returns}
For $s_t=(m-t)^p$, $p>1$, divide \eqref{eq:singleton} by $s_t$. Each ratio on the right is largest at $t=1$. The order with a singleton works exactly for $p\ge p_*(n,m)$, where
\[
   \sum_{j=1}^{m-n}\left(1-\frac{j}{m-1}\right)^{p_*}=1 .
\]
The sum decreases continuously from a value above one at $p=1$ to zero. At $n=3,m=6$ its values $29/25$ and $99/125$ at $p=2,3$ give the transition in the introduction. For fixed $n$, $p_*/(m-1)\to\log 2$. Indeed, at $p=c(m-1)$ each term converges to $e^{-cj}$ and is bounded by it. For $c>0$ the limiting sum $1/(e^c-1)$ crosses one at $\log 2$. Beyond the lengths in Theorem~\ref{thm:boundary}(ii) this threshold concerns only orders with a singleton.

\subsection{A rule known only by its direction}
Suppose next that every agent uses her own rule and that the designer knows only a class to which all the rules belong.

\begin{theorem}[Two directions]\label{thm:worlds}
Consider orders that work for every choice of rules from a class.
\begin{enumerate}[label=(\roman*)]
\item Let $G$ have $n\ge2$ vertices and no isolated vertices and let $h\ge1$. The possible lengths for $\D$ are the integers from zero through $h(n+\alpha(G))$, as for arbitrary additive values. For $h=1$ the universal words for the two domains coincide, and no length exceeds $2n-1$.
\item For $n\ge3$ the spectrum of $\C_0$ on $K_n$ equals that of standard Borda, $[0,n+1]\cup\{2n\}$. For $n\ge4$ the spectrum of $\C_1$ on $K_n$ equals that of positive Borda.
\end{enumerate}
\end{theorem}
\begin{proof}
(i) Flat scores force the counts across an edge to differ by at most $h$. The vector $(1,0,\ldots,0)$ forces every owner of more than $h$ goods to start after all her neighbours. Such owners are therefore pairwise nonadjacent and have at most $2h$ goods each. This gives the upper bound. For attainment give $h$ turns each to the agents outside a maximum independent set, then $2h$ each to those in it. Every prefix works for all additive values. Each neighbour has picked $h$ times before a bundle in the set can leave up to $h$ survivors. For $h=1$ the two necessary conditions already suffice for all additive values, since every neighbour of a pair picked before both its goods.

(ii) This combines Theorem~\ref{cor:spectra}, Theorem~\ref{thm:standard} and \cite[Theorem 7.5]{FD}.
\end{proof}

Thus standard Borda is least favourable for attainable lengths in $\C_0$ on $K_n$ for $n\ge3$, as is positive Borda in $\C_1$ for $n\ge4$. Individual orders can still fail (Example~\ref{ex:separation}). For convex rules just two extreme vectors, flat scores and a single valuable good, already force the length bound for arbitrary additive values. The contrast is particularly visible on a cycle. Under $\D$ the maximum is $\floor{3n/2}$, whereas for $\C_1$ it is $9n/2+O(\sqrt n)$ by the interlacing argument in Section~\ref{sec:complete}.

\subsection{Scores from random values}
The shape of the score vector also has a probabilistic interpretation. Suppose that an agent's values for the $m\ge2$ goods are independent draws from a continuous distribution on $[0,\infty)$ with finite mean. Her ranking then carries no information about the unordered values. Given the ranking, the conditional expected value of her $r$th best good is the expected $r$th largest value $s_r$.

\begin{proposition}\label{prop:random}
Let $Q$ be the quantile function of the distribution. If $Q$ is concave, for instance if there is a density that is nondecreasing on its support, an interval, then $s\in\C_1$. If $Q$ is convex, for instance if the density is nonincreasing on such a support, then $s\in\D$. For the uniform distribution on $[l,l+g]$ the vector $s$ is a multiple of $c_\theta$ with $\theta=1+(m+1)l/g$. In particular positive Borda corresponds to $l=0$.
\end{proposition}
\begin{proof}
Write the values as $Q(U_1),\ldots,Q(U_m)$ with independent uniform $U_i$. Let $b_k$ be the expected $k$th smallest value and $b_0=\lim_{u\to0}Q(u)\ge0$. A point $u$ lies between the $k$th and $(k+1)$st smallest $U_i$ exactly when $k$ of them are below $u$. Integrating $Q'$ over this event gives
\[
 b_{k+1}-b_k=\int_0^1\binom mk u^k(1-u)^{m-k}Q'(u)\,du
           =\frac{1}{m+1}\,\mathbb E\,Q'(V_k)\qquad(0\le k<m),
\]
where $V_k$ has the beta distribution with parameters $k+1$ and $m-k+1$. It increases stochastically with $k$. If $Q'$ is nonincreasing, so are these differences. Since $s_r=b_{m+1-r}$, the gaps $d_r$ weakly increase towards the bottom, and $s_m=b_1\ge b_1-b_0\ge b_2-b_1=d_{m-1}$. If $Q'$ is nondecreasing the gaps weakly decrease. For the uniform distribution $Q'=g$, all differences equal $\lambda=g/(m+1)$ and $s_r=l+(m+1-r)\lambda=\lambda(m-r+1+l/\lambda)$.
\end{proof}
With independent samples across agents, conditioning on the whole ranking profile fixes the bundles and gives these expected scores. Universality for $\C_1$ thus guarantees EFX in conditional expected values for concave quantiles. It makes no claim about every realisation.

\section{Two linear tests for monotone gaps}\label{sec:scans}
To test a whole class of rules we first reduce the rankings that matter. Fix an arc $i\to j$ on which $j$ retains $k$ goods, and put $\ell=b_i+b_j$.

\begin{lemma}[Pair order {\cite[Section 2]{FD}}]\label{lem:order}
In maximising the retained target value minus the own value for nonincreasing scores, one may assume both of the following.
\begin{enumerate}[label=(\roman*)]
\item The $\ell$ goods of the pair appear in turn order.
\item An outside good originally following $v$ goods of the pair is placed in a gap after $w\ge v$ pair goods. These placements can be chosen independently.
\end{enumerate}
\end{lemma}
\begin{proof}
Sort the target goods within their occupied ranks by turn. This preserves their multiset of scores and respects the own-good constraints, since earlier targets have fewer required predecessors. In this order, raise each target to just after its last required predecessor among earlier own and target goods, or to the top if there is none. This can only improve target scores and lower own scores. The result satisfies (i) and every outsider now follows the earlier pair goods. Conversely, all placements in (ii) satisfy the own-good constraints. The first $k$ targets may be kept, since they are the highest ranked targets.
\end{proof}

Write $z_v$ for the number of outside goods originally after exactly $v$ pair goods, $0\le v\le\ell$, and put $Z_u=\sum_{v=0}^u z_v$. Give the pair steps weights $-1$ on own goods, $+1$ on the first $k$ targets, and $0$ on the remaining targets. The partial sums $P_0=0,P_1,\ldots,P_\ell$ form the \emph{walk} of the arc. In a ranking from Lemma~\ref{lem:order}, the height $H_r$ after rank $r$ is $P_u$ if $u$ pair goods have appeared. The signed difference, called the \emph{defect}, is
\begin{equation}\label{eq:parts}
 \sum_{r=1}^m (s_r-s_{r+1})H_r,\qquad s_{m+1}=0 .
\end{equation}
This follows by summation by parts. A positive defect is a violation. For an unbounded class of scores we test only its sign, since rescaling a violation could make the supremum infinite.

Merging the two turn lists gives the walk and all $z_v$ in $O(1+\ell)$ time, even when most goods belong to outsiders. Both tests below take linear time in $\ell$.

\subsection{Gaps increasing towards the bottom}
Write $M_u=\max_{v\ge u}P_v$ and define
\begin{equation}\label{eq:D}
 D_u= Z_u M_u + \sum_{v=u+1}^{\ell}(P_v+z_v M_v),\qquad 0\le u\le\ell .
\end{equation}
One backward pass gives all $M_u$ and the suffix sums in \eqref{eq:D}. At $u=0$ this is the exact positive-Borda defect of \cite[Theorem 2.7]{FD}. Indeed, in \eqref{eq:parts} each height has weight one. An outside good released in gap $v$ contributes at most $M_v$, and these maxima can be attained together.

\begin{theorem}[Suffix test]\label{thm:cut}
For fixed $k$ an arc passes throughout $\ct$ if and only if
\begin{equation}\label{eq:test}
 P_\ell=k-b_i\le0,\qquad
 D_u-(1-\theta)P_\ell\le0\qquad(0\le u\le\ell,\ u<m).
\end{equation}
A violating score and ranking can be recovered in linear time in $m$.
\end{theorem}
\begin{proof}
Assume $m\ge1$. Besides the constant vector, use the caps
\[
 s^{(a)}_r=\min\{m-r+\theta,m-a-1+\theta\},\qquad 0\le a<m.
\]
Every such vector belongs to $\ct$. Conversely the coefficient of cap $a$, for $0\le a\le m-2$, may be taken as $d_{a+1}-d_a$ with $d_0=0$. The residual constant is $s_m-\theta d_{m-1}$, or $s_1$ for $m=1$. The last cap is constant. Since the retained set can be chosen by rank, the comparison is linear in the vector. The constant gives the first test.

For cap $a$, \eqref{eq:parts} sums the heights at ranks $a+1,\ldots,m$ and subtracts $(1-\theta)P_\ell$. Suppose that the first $a$ ranks contain $u$ pair goods. If $M_u\le0$, all remaining heights are nonpositive and their weights, including the final weight $\theta$, are nonnegative. Otherwise at most $Z_u$ already released outsiders remain to contribute at most $M_u$ each. Outsiders released in later gaps $v$ contribute at most $M_v$ each. The pair goods contribute $\sum_{v>u}P_v$. This gives the bound in \eqref{eq:test}.

For each tested $u$, choose $a=u$ and put the first $u$ pair goods alone at the top. Insert each outsider from gap $v$ at a maximum of $P$ at or after $\max(u,v)$. This realises the expression in \eqref{eq:test}. Storing a maximising index for each suffix is sufficient to construct the ranking. For the other agents use chronological rankings.
\end{proof}

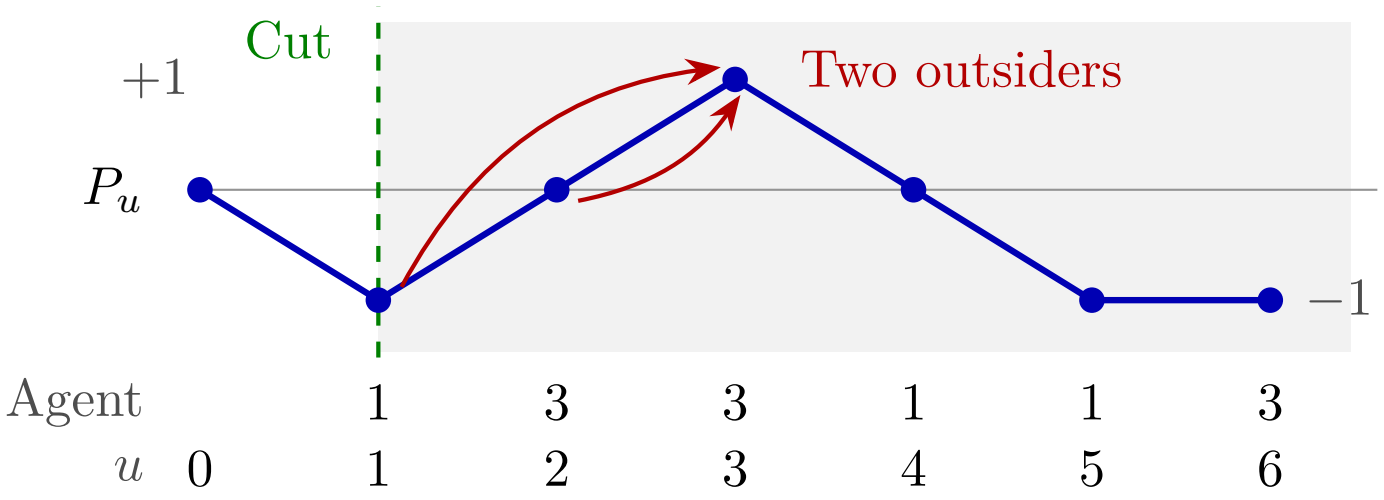
\begin{figure}[tb]
\centering
\begin{tikzpicture}[x=1.18cm,y=.73cm,>=Stealth,font=\small]
\fill[tint] (1,-1.47) rectangle (6.45,1.52);
\draw[slate!60] (0,0)--(6.6,0);
\draw[sea,thick,dashed] (1,-1.52)--(1,1.66);
\draw[deep,line width=1.2pt] (0,0)--(1,-1)--(2,0)--(3,1)--(4,0)--(5,-1)--(6,-1);
\foreach \x/\y/\a in {0/0/{},1/-1/{1},2/0/{3},3/1/{3},4/0/{1},5/-1/{1},6/-1/{3}}{
 \fill[deep] (\x,\y) circle(2.4pt);
 \node at (\x,-1.93) {\a};
 \node at (\x,-2.53) {\x};
}
\node[anchor=east,text=slate] at (-.2,-1.93){Agent};
\node[anchor=east,text=slate] at (-.2,-2.53){$u$};
\node[anchor=east] at (-.2,0){$P_u$};
\node[sea,anchor=east] at (.86,1.36){Cut};
\draw[rust,->,thick] (1.13,-.88) to[bend left=27] (2.92,1.11);
\draw[rust,->,thick] (2.12,-.1) to[bend right=22] (3.03,.86);
\node[anchor=west,rust] at (3.25,1.1){Two outsiders};
\node[anchor=west,slate] at (6.08,-1){$-1$};
\node[anchor=east,slate] at (.05,1){$+1$};
\end{tikzpicture}
\caption{The arc $1\to3$ in $\word{12323113}$ with one deletion. The pair steps are $-,+,+,-,-,0$. The two outside goods can both enter gap 3. Cutting off the first height changes the worst defect from zero to one.}\label{fig:walk}
\end{figure}

\begin{example}\label{ex:separation}
The word in Figure~\ref{fig:walk} passes positive Borda on $K_3$ (the six values $D_0$ are all nonpositive). In the ranking $\word{13524678}$ of agent 1, her levels are $(8,3,2)$ and agent 3 keeps $(7,6)$ upon deletion of good 8. The totals tie at 13. Capping the scores at 7 changes just the first total, to 12. Adding a small positive multiple of the original levels makes scores strict and leaves this violation intact.
\end{example}

\begin{corollary}[A transfer criterion]\label{cor:transfer}
Suppose $P_\ell\le0$. If there are no positive heights, the comparison passes for every nonincreasing nonnegative vector. If $P$ never goes negative before its last positive height, the test for $\ct$ is exactly the test for the single rule $c_\theta$.
\end{corollary}
\begin{proof}
In the first case use \eqref{eq:parts}. In the second, through the last positive height,
\begin{equation}\label{eq:diff}
 D_u-D_{u-1}=-P_u+Z_{u-1}(M_u-M_{u-1})\le0 .
\end{equation}
Later cuts cannot violate the comparison. The cut at zero uses $c_\theta$.
\end{proof}

\subsection{Gaps decreasing towards the bottom}
The constant vector and $s_r=(t-r+1)_+$, $1\le t\le m$, generate the cone $\D$ of Section~\ref{sec:why}. Indeed the gap vectors of the first $m-1$ nonconstant generators are prefixes of ones. Here \eqref{eq:parts} uses a prefix of heights.
\begin{proposition}[Prefix test]\label{prop:DD}
The comparison passes on $\D$ exactly when $P_\ell\le0$ and the following inequalities hold.
\begin{equation}\label{eq:E}
 E_u=\sum_{v=1}^u P_v+\sum_{v=0}^{u}z_v\max\{0,P_v,\ldots,P_u\}\le0,
 \qquad 0\le u\le\ell .
\end{equation}
\end{proposition}
\begin{proof}
Among prefixes containing exactly $u$ pair goods, each released outsider may contribute a height in its available range or be postponed until after the prefix. Choose a maximising gap for each positive contribution, then end the prefix immediately after the selected goods and the $u$ pair goods. This attains $E_u$. An empty prefix contributes zero.

Store the maxima in \eqref{eq:E} in a decreasing stack with weights $z_v$. At step $u$ pop all entries at most $p=\max(0,P_u)$, then push $p$ with weight $z_u$ plus the popped weights. Maintaining the weighted sum and the prefix sum of $P$ takes constant time per push or pop. Each step creates one entry, popped at most once.
\end{proof}

\subsection{Budgets and single rules}
Values are monotone, so a word that passes with $h$ deletions also passes with $h+1$. A binary search therefore finds the least common budget of a word with $O(\log m)$ runs of either test on every arc.

For one prescribed vector $s$ the maximum of \eqref{eq:parts} can be found by dynamic programming. Let $u$ pair goods and $z$ outsiders be placed so far. The next good may be the next pair good, or an outsider if $z<Z_u$. By Lemma~\ref{lem:order} these transitions describe exactly the rankings that need to be tried, so $O((\ell+1)(m-\ell+1))$ steps suffice.

\section{Which lengths survive uncertainty?}\label{sec:complete}
Why can a half-step matter? On any graph and at any budget $h\ge1$, the constant scores force $|b_i-b_j|\le h$ across each edge. Hence $a=-P_\ell=b_i-(b_j-h)_+$ lies between zero and $2h$. When $a=0$ the test is independent of $\theta$. Otherwise each cut in \eqref{eq:test} requires
\[
                         \theta\ge1+D_u/a .
\]
Since $D_u$ is integral, every threshold has reduced denominator at most $2h$. This holds for a fixed word and hence also for the existence of a word of a given length. At $h=1$ the only possible change strictly between zero and one is at $1/2$, and it can only come from the larger bundle looking at the smaller one.

We now fix $h=1$ and $0\le\theta\le1$. The class $\ct$ contains positive Borda throughout and includes standard Borda at $\theta=0$. Three agents already realise the half-step.

\begin{theorem}[Complete graphs]\label{cor:spectra}
Let $n\ge3$ and $0\le\theta\le1$. On $K_n$ every length from zero through $n+1$ and the length $2n$ work throughout $\ct$. The only additional lengths are
\[
\begin{array}{c|ccc}
 &0\le\theta<1/2&1/2\le\theta<1&\theta=1\\\hline
 n=3&\varnothing&7&5,7,9,10\\
 n=4&\varnothing&\varnothing&7,9\\
 n\ge5&\varnothing&\varnothing&2n-1 .
\end{array}
\]
At $2n$, the $n!$ snakes are the only orders if $\theta<1$. At $\theta=1$ all $n!\,2^{n-1}$ positive-Borda orders at $2n$ and all $n!$ at $2n-1$ survive.
\end{theorem}

A cap on the scores isolates a late turn at which an observer fell behind. For the constructions we also need the exact cost of alternating the order of two agents.

\subsection{Two inequalities for ordered turns}
A target's $r$th good is available at the observer's $r$th pick whenever the latter comes first. Thus $p_i(r)<p_j(r)$ for all retained indices $r$ suffices for $i\to j$. The next two facts quantify what happens when this matching fails.

\begin{lemma}[Late pick]\label{lem:late}
If $p_j(r)<p_i(r)$ and $j$ retains at least $r$ goods, then universality on $\ct$ requires
\begin{equation}\label{eq:late}
       \sum_{v=r}^{b_i}c_\theta(p_i(v))\ge m-2r+1+\theta .
\end{equation}
\end{lemma}
\begin{proof}
Put the first $r-1$ own goods and first $r$ targets at the top in turn order, leaving all other goods in chronological order. Each raised good preceded $p_i(r)$, so the ranking is attainable and later own goods keep their ranks. Cap $c_\theta$ at its value at rank $2r-1$. The top block now favours the target by exactly one copy of this value. This proves \eqref{eq:late}. The same argument applies to any initial block of own and target goods that precedes the next own pick, as in \cite[Lemma 6.1]{FD}.
\end{proof}

\begin{lemma}[Paired turns]\label{lem:pairs}
Let $j$ retain $r\ge1$ goods and let $i$ have at least $r$. Restrict the turn sequence to these first $r$ targets and all own goods. Suppose its first $2r$ turns form $r$ pairs, one own and one target in each. Let $\epsilon_t=1$ if the target is first in pair $t$ and $-1$ otherwise. If there is no positive sign, the comparison passes. Otherwise, with $b$ the last positive index, the exact condition for $\ct$ is
\begin{equation}\label{eq:pairs}
 p_i(b)-2b+
 \max_{0\le u<b}\sum_{t=u+1}^{r}\epsilon_t
 \ \le\ \sum_{v=r+1}^{b_i} c_\theta(p_i(v)).
\end{equation}
\end{lemma}
\begin{proof}
Unretained targets may be counted as outsiders. Their original turns follow every retained target and after the last retained target the walk cannot rise. In the reduced sequence their release is after all retained goods, so treating them as outsiders still keeps them below the retained targets and respects every own-good constraint.

The pair heights are $(\epsilon_t,0)$. Through the last positive peak, the suffix maximum is one. All $p_i(b)-2b$ outsiders before the closing step of that peak can contribute one. Later outsiders up to the end of the pairs can contribute zero. After the pairs, heights only decrease and the remaining own goods cost their chronological scores. At cut zero the left side less the right side is therefore the defect with the full sign sum. By \eqref{eq:diff}, a cut before the last peak subtracts the prefix area of the pair heights. Its minimum occurs at a pair boundary since a negative first step is followed by a zero height. Later cuts cannot violate the test. This gives \eqref{eq:pairs}.
\end{proof}

\subsection{Why a single extra good is different}
\begin{proof}[Proof of Theorem~\ref{cor:spectra}]
For $m\le n+1$ use distinct agents, then repeat the last one if needed. Otherwise put $m=nk+d$, $0\le d<n$. Exactly $d$ agents have $k+1$ picks and all others have $k$. We distinguish how many agents can set the late-pick bound.

\emph{Equal sizes.} The latest $(k-1)$st turn is at least $n(k-1)$. Apply \eqref{eq:late} from its owner towards any other agent. The last two goods are worth at most $2n-1+2\theta$, giving
\[
                       \theta\ge(n-2)(k-2).
\]
For $k=2$ use the snake. For $k\ge3$ only $n=k=3,\theta=1$ survives, and $\word{123321123}$ works by \eqref{eq:pairs}.

\emph{At least two larger bundles.} The latest $k$th turn is at least $nk$. Some large owner picked for the $k$th time earlier. The observer has at most two goods left including this pick, worth at most $2d-1+2\theta$. Thus \eqref{eq:late} gives
\[
                     \theta\ge(n-2)k+2-d.
\]
Only $k=1,d=n-1,\theta=1$ remains.

\emph{One larger bundle.} Here $k\ge2$. Let $x$ be its owner and write $x_r$ for her $r$th turn. We claim that $x$ must take the last two turns and that $x_{k-1}\ge n(k-1)$. If a small owner had the latest $k$th turn, \eqref{eq:late} towards $x$ would require it by $2k-1$, before $nk$. Thus $x_k=m-1$.

Now suppose a small owner has the latest $(k-1)$st turn, at $t\ge n(k-1)$. Use the same cap towards $x$ at rank $2k-3$. Rank the observer's final good at its chronological position and move the surviving target $x_k$ immediately below it. This is feasible because $x_k$ follows all the small turns. The last own good therefore pays for that target with only one unit to spare. The comparison requires $m-t+\theta+1\ge m-2k+3+\theta$, hence $t\le2k-2$, a contradiction.

In the opposite direction use \eqref{eq:late} from $x$ at $k-1$. Her last two turns are worth $1+2\theta$, so
\begin{equation}\label{eq:oneextra}
           2\theta\ge x_{k-1}-2(k-1)\ge(n-2)(k-1).
\end{equation}
This leaves $k=2$ with $n=3,4$, or $n=k=3$. For $k=2$ use $S\,x\,\rev S\,x\,x$ with $S$ a list of the small owners. Each small owner matches the two survivors of $x$ and has turn sum $2n$, enough against a singleton. The large owner needs $n+2+3\theta\ge2n+\theta$, exactly \eqref{eq:oneextra}. For $n=k=3,\theta=1$ use $\word{1233212311}$. On an arc to agent 1 the signs are $+,-,-$, and on an arc from agent 1 they are $-,+$. Between agents 2 and 3 they alternate. Substitution in \eqref{eq:pairs} proves the claim.

\emph{Counting the orders.} At $2n$, any pair starting after turn 1 must be worth at least the first good at its chronological ranks under $c_\theta$. Its turn sum is therefore at most $m+1+\theta$, hence at most $m+1$ for $\theta<1$. The first pair meets the latter bound too. The average is $m+1$, forcing complementary turns. At $\theta=1$, every positive-Borda order of length $2n-1$ or $2n$ has bundles of size at most two with chronological sums at least $m$ \cite[Proposition 4.4 and Theorem 4.5]{FD}. Since $f(v)\ge vf(m)/m$, each bundle still beats a singleton under the concave transformation. This gives existence at $2n-1$ and preserves both counts.
\end{proof}

\begin{theorem}[Standard Borda]\label{thm:standard}
On $K_n$ with $n\ge3$, standard Borda alone has the spectrum $[0,n+1]\cup\{2n\}$ in integers. Exactly the $n!$ snakes work at $2n$.
\end{theorem}
\begin{proof}
The short words and the snake work by Theorem~\ref{cor:spectra}. For $n+2\le m\le2n$ Proposition~\ref{prop:fixed} applies. With $a=2n-m$, \eqref{eq:fixed} forces $a=0$. All bundles are then pairs, and the same averaging argument gives complementarity. For longer drafts the last good is worthless. The final two agents can therefore afford very few earlier turns by other agents. Appendix~\ref{app:standard} gives the argument.
\end{proof}

\subsection{When a construction transfers unchanged}
\begin{lemma}[Interlacing]\label{lem:inter}
Let $q_1<\cdots<q_a$ be the leader's turns and $p_1<\cdots<p_b$ the follower's, with $2\le a\le b\le a+1$ and
\[
 q_1<p_1<q_2<p_2<\cdots<q_a<p_a.
\]
Both comparisons are universally EFX in $\ct$ exactly when
\begin{equation}\label{eq:inter}
                   p_{a-1}\le a-1+\sum_{v=a}^b c_\theta(p_v).
\end{equation}
\end{lemma}
\begin{proof}
The leader matches all survivors. The follower has $a-1$ positive signs in Lemma~\ref{lem:pairs}, giving \eqref{eq:inter}.
\end{proof}
At $\theta=1$ this is precisely the positive-Borda condition in \cite[Corollary 4.7]{FL}. Thus an entire construction transfers by checking the relative order on its edges. The path and cycle constructions of \cite[Theorems 4.8 and 4.9]{FL} have this property. They give $\floor{9n/2}-12$ goods on paths for $n\ge14$ and $\floor{9n/2}-24-(n\bmod 2)$ on cycles for $n\ge32$. Positive Borda belongs to $\C_1$, so the upper bounds transfer as well.

\section{How many deletions do permutation rounds need?}\label{sec:rounds}
Let $W$ consist of $T$ full permutations of $[n]$, $n\ge2$. For $1\le h<T$ put
\[
 K=T-h,\quad C=n\binom{h+1}{2},\qquad S_i=\sum_{t=K+1}^T(u_i(t)-1),
\]
where $u_i(t)$ is the position of $i$ in permutation $t$, starting at one. With $h\ge T$ the comparison is vacuous.

In the first $K$ rounds let $\epsilon_t=1$ if $j$ precedes $i$ and $-1$ otherwise. When there is a positive sign let $b$ be its last index. Since the last $h$ own goods have chronological value $C-S_i-(1-\theta)h$, Lemma~\ref{lem:pairs} gives
\begin{equation}\label{eq:round}
 (n-2)(b-1)+u_i(b)-2+\max_{0\le r<b}\sum_{t=r+1}^{K}\epsilon_t
        +S_i+(1-\theta)h\le C .
\end{equation}
An arc without a positive sign requires no test. Compared with the positive-Borda formula of \cite{FL}, the crucial change at $\theta=1$ is that the adversary can suppress an initial segment of the sign sum.

\begin{theorem}[Optimal permutation rounds]\label{thm:rounds}
On $K_n$, some order of $T$ permutation rounds is universal for $\ct$ with budget $1\le h<T$ if and only if
\begin{equation}\label{eq:opt}
 n\binom{h+1}{2}\ \ge\ (n-2)(T-h-1)
   +\ceil{\frac{(n-1)(h+1)}2}+(1-\theta)h .
\end{equation}
\end{theorem}
\begin{proof}
Put $A=(n-2)(K-1)$. Alternate a permutation and its reverse for $K$ rounds. In \eqref{eq:round} the last positive index is either $K$, with suffix maximum one, or $K-1$, with maximum zero. The first three terms together are at most $A+u_i(K)-1$ in both cases. It suffices to balance the sums of zero-based positions in rounds $K,\ldots,T$ within one of each other.

Pairs of mutually reversed rounds give equal sums. When $h+1$ is odd, use one triple of rounds starting with round $K$. Relabel its first permutation as $1,\ldots,n$. Let $L$ list the labels with the parity of $n$ in descending order, and $R$ the others in descending order. Use $LR$ and $RL$ for the next two rounds. The three positions of a label sum to $n+2+|R|$ in $L$ and to $n+1+|L|$ in $R$. These differ by at most one, which proves sufficiency.

For necessity let $x$ start round $K$ and let $l$ be the length of the final run of rounds through $K$ started by $x$. Suppose first $l<K$ and put $p=u_x(K-l)\ge2$. For each $i\ne x$ use the arc $i\to x$. At $b=K$ the suffix sum is at least $l$, with one more if $i$ followed $x$ in round $K-l$. Thus, after subtracting $A+(1-\theta)h$, the left side of \eqref{eq:round} is at least
\[
 S_i+u_i(K)-1+(l-1)+\mathbf 1_{\{u_i(K-l)>p\}}.
\]
For $x$ choose a target preceding $x$ in round $K-l$. Then $b=K-l$ and the suffix starting there has sum $1-l$. The corresponding lower bound is
\[
                   S_x+p-1-(n-1)l.
\]
The extra terms cancel, since $(n-1)(l-1)+(n-p)+p-1-(n-1)l=0$. The mean of the $n$ lower bounds is therefore $(n-1)(h+1)/2$. Each bound is integral, so the maximum is at least the ceiling of this mean.

If $l=K$, test only $i\to x$ for $i\ne x$. Their mean after the same subtraction is at least $n/2+K-1+(n-2)h/2$, since the other $n-1$ agents occupy positions $2,\ldots,n$ at $K$ and have average zero-based position at least $(n-2)/2$ thereafter. This suffices if $2K-1\ge h$. Otherwise $h\ge 2K\ge2$ and \eqref{eq:opt} holds automatically. Indeed its right side is at most
\[
 (n-2)(h/2-1)+(n-1)(h+1)/2+1/2+h\le n h(h+1)/2 .
\]
\end{proof}

\begin{example}
Let $n=3$, $T=9$, $h=2$ and $\theta=1$. Both sides of \eqref{eq:opt} are 9. Take $(\word{123}\,\word{321})^3\,\word{123}$ followed by $\word{312}\,\word{231}$. In the ordinary snake the observer last in round 7 needs 10 in \eqref{eq:round}. Balancing the last three permutations saves one deletion.
\end{example}

\subsection{How close is the snake?}
\begin{corollary}\label{cor:snake}
On any graph with an edge, the snake of alternating permutations needs at most one more deletion than an optimal sequence of $T$ permutation rounds. For fixed $n\ge3$ and $\theta$ the two budgets are both $\sqrt{2(n-2)/n}\sqrt T+O(1)$.
\end{corollary}
\begin{proof}
Orient an edge so $j$ precedes $i$ at $K$. Necessarily $C\ge(n-2)(K-1)+1+(1-\theta)h$. For the snake a sufficient bound, exact on $K_n$, is
\[
                  C\ge(n-2)K+(n-1)\floor{h/2}+1+(1-\theta)h .
\]
In fact each reversed pair contributes $n-1$ to $S_i$ and for odd $h$ the extra term is $n-u_i(K)$. Substitution in \eqref{eq:round} gives the bound, attained for a last agent in round $K$ with a neighbour. Increasing $h$ by one bridges the bounds since $n(h+1)\ge(n-1)\floor{(h+1)/2}+1-\theta$. The asymptotic follows by solving the quadratic bounds.
\end{proof}
For positive Borda alone the leading constant in \cite[Theorem 3.4]{FL} is smaller for $n\ge3$. The ability to cap scores changes the optimum even in its first-order term.

\subsection{One final run}\label{sec:unequal}
Unequal bundles can save a constant fraction of the deletions for positive Borda \cite[Theorem 3.6]{FL}. How much can they save throughout $\ct$? After $T$ arbitrary permutations we give one agent all of the last $h$ turns and set the budget to $h$.

\begin{theorem}[Rounds followed by one final run]\label{thm:unequal}
Fix $n\ge3$ and $\theta\ge0$. Consider the words on $K_n$ that consist of $T$ permutation rounds followed by $h$ turns of one agent. The least $h$ for which some such word is universal for $\ct$ with budget $h$ is
\[
 \kappa_n\sqrt T+O(1),\qquad \kappa_n=\sqrt{\frac{2n(n-2)}{(n-1)(n+3)}} .
\]
Consequently the least budget for unrestricted words of length $m$ is at most $\kappa_n\sqrt{m/n}+O(1)$.
\end{theorem}
\begin{proof}
Let $x$ own the final run. We may assume $h=O(\sqrt T)$ and let $T$ be large. Put $K=T-h$ and $\beta=\floor{(T-1)/(n-1)}$. We use Lemma~\ref{lem:pairs} on every arc.

\emph{Lower bound.} Let $b$ be the last round in which $x$ is not last, or zero if there is none. For $b>0$ take the agent $i$ who finishes that round. On $i\to x$ all $T$ goods from the rounds are retained, and the suffix starting at $b$ has sign sum $1-(T-b)$. As $p_i(b)=nb$, \eqref{eq:pairs} implies
\[
        0\ge nb-2b+1-(T-b)=(n-1)b+1-T .
\]
Thus $b\le\beta$, and $x$ finishes every round after $\beta$. On $x\to i$ for any other agent $i$, the first $K$ goods are retained. The last positive index is $K$ with $p_x(K)=nK$, and the suffix after $\beta$ contributes $K-\beta$. The turns of $x$ in the last $h$ rounds and in the final run are worth $h^2+n\binom h2+\theta h$ and $\binom h2+\theta h$. So \eqref{eq:pairs} requires
\begin{equation}\label{eq:unequal}
 (n-1)K-\beta\ \le\ h^2+(n+1)\binom h2+2\theta h .
\end{equation}
Since $n-1-\frac1{n-1}=\frac{n(n-2)}{n-1}$, this gives $\frac{n(n-2)}{n-1}T\le\frac{n+3}2h^2+O(h)$, whence $h\ge\kappa_n\sqrt T-O(1)$.

\emph{Construction.} Let $S$ list the other $n-1$ agents. For $T$ rounds alternate $S$ and its reverse. Place $x$ first in the rounds $\beta,\beta-2,\ldots$ and last in all others, and append $h$ turns of $x$. On $i\to x$ the signs alternate through round $\beta$, ending positive, and are negative afterwards. The best suffix sum is $1-(T-\beta)$ and $p_i(\beta)\le n\beta$, so \eqref{eq:pairs} holds by the definition of $\beta$. On $x\to i$ the condition is \eqref{eq:unequal}. Between two other agents the signs alternate through round $K$, so the left side of \eqref{eq:pairs} is at most $(n-2)T$. Their positions in the last $h$ rounds alternate between $u$ and $n-u$, so these turns are worth $\frac{n+2}2h^2+O(h)$. As $n(n+2)>(n-1)(n+3)$, we have $\frac{n+2}2\kappa_n^2>n-2$. These comparisons therefore hold for $h=\kappa_n\sqrt T+O(1)$. Since $\beta\ge T/(n-1)-1$, the slack in \eqref{eq:unequal} is at least $\frac{n+3}{2}(h^2-\kappa_n^2 T)+\frac{n-3}{2}h-1$, positive for $h\ge\kappa_n\sqrt T+1$.

\emph{All lengths.} Take $h_0=\ceil{\kappa_n\sqrt{m/n}}+1$ and write $m-h_0=nT+r$ with $0\le r<n$. Then $T=m/n-O(\sqrt m)$, so $h=h_0+r$ satisfies $\kappa_n\sqrt T+1\le h=\kappa_n\sqrt T+O(1)$ and $nT+h=m$.
\end{proof}

By Corollary~\ref{cor:snake} permutation rounds need $\sqrt{2(n-2)/n}\sqrt T+O(1)$ deletions. The new constant is smaller by the factor $n/\sqrt{(n-1)(n+3)}$, which is $\sqrt3/2$ for $n=3$. For $\theta\le1$ the order of magnitude is right for all words, since positive Borda alone needs more than $\sqrt{m/(216n)}$ deletions \cite[Theorem 3.5]{FL}.

\begin{remark}[Positive Borda alone]\label{rem:unequalborda}
For the fixed positive-Borda vector one takes the full sign sum in \eqref{eq:pairs}, as follows from the cut at zero. Then $x$ can lead all of the first $\floor{T/n}$ rounds. The constant drops to $\sqrt{2(n-2)(n+1)/(n(n+3))}$, which is best possible for one final run \cite[Theorem 3.6 and Proposition 3.7]{FL}. The difference is visible on $K_3$ with $4\,800$ goods. For positive Borda, $1\,591$ rounds and 27 final turns suffice at budget 27 \cite{FL}. No choice of those rounds works for $\C_1$. With $K=1\,564$ and $\beta=795$, inequality \eqref{eq:unequal} would require $2\,333\le2\,187$.
\end{remark}

\section{What does a bound on the ratio buy?}\label{sec:ratio}
Fix a budget $h\ge1$ and bound each agent's best score by $R$ times her worst. Knowing also that the scores are concave makes a large difference. For instance, for $n\ge3$ and $h=1$, every $R$ permits $2n$ goods on $K_n$ with concavity. Without it, as soon as $R>2$ the maximum is $n+1$.

\subsection{With concavity}\label{sec:spread}
Fix a word and a budget $h$. On an arc $i\to j$ write $\delta=b_i-\pos{b_j-h}=-P_\ell$ for the excess of own goods. Use the cuts $D_u$ and suffix maxima $M_u$ of Theorem~\ref{thm:cut}. For $R>1$ the exact test for all concave scores with $s_1\le R s_m$ is $\delta\ge0$ and
\begin{equation}\label{eq:spreadtest}
 D_u+\delta\ \le\ \delta\,\frac{m-1-u}{R-1}
 \qquad(0\le u\le\ell,\ u<m,\ M_u>0).
\end{equation}
At $R=1$ only the count matters. Thus if the counts pass, a single scan per arc gives the largest admissible ratio. Take the minimum of
$1+\delta(m-1-u)/(D_u+\delta)$ over the indicated cuts with $D_u+\delta>0$, with empty minimum $+\infty$.

\begin{proof}
Put $\theta_t=(m-t)/(R-1)$. The class is generated by the constant vector and
\[
  s^{(t)}_r=\min\{m-r,m-t\}+\theta_t\qquad (1\le t<m).
\]
Indeed the coefficient of $s^{(t)}$ is $d_t-d_{t-1}$ with $d_0=0$, leaving the nonnegative constant $s_m-(s_1-s_m)/(R-1)$. For the cap at $t=u+1$, put $u$ pair goods first and send each outsider to its best available height. As in Theorem~\ref{thm:cut}, this gives defect $D_u+\delta-\delta\theta_{u+1}$, proving necessity.

Conversely, suppose the first $t-1$ goods include $u$ pair goods and $q$ outsiders. The latter forgo at least $qM_u$ in total, so the left side of \eqref{eq:spreadtest} falls by at least $qM_u$ and the right side by $q\delta/(R-1)$. This suffices if $M_u\ge\delta/(R-1)$. Otherwise each of the $m-t$ heights charged by the remaining unit gaps is at most $M_u$, so their sum is at most $\delta\theta_t$. This also covers nonpositive suffix maxima.
\end{proof}

\parhead{An exact threshold at equal sizes}
For $m=nk$, $k\ge3$, $n\ge3$, the largest ratio compatible with a universal EFX order on $K_n$ is
\begin{equation}\label{eq:equalratio}
                    R^*=2+\frac{2n-1}{(n-2)(k-2)}.
\end{equation}
Indeed, flat scores force equal bundles. Set $r=k-1$. The latest $r$th turn used in Theorem~\ref{cor:spectra} requires $\theta_{2r-1}\ge(n-2)(k-2)$, proving the upper bound. For sufficiency alternate a permutation and its reverse. Corollary~\ref{cor:snake} at $h=1$ gives $D_u+1\le(n-2)(k-2)$ for every cut. This proves \eqref{eq:spreadtest} at $R^*$ through $u=2r-2$. The only possible later positive peak is $u=2r-1$. There $D_u$ falls by one by \eqref{eq:diff}, whereas the right side falls by $1/(R^*-1)<1$.

\subsection{Without concavity}
Scale additive values to $[1,R]$ and write $\mathcal R_R$ for this domain. Put $D=\max\{0,\ceil{R-1-h}\}$. An agent with identically zero values poses no constraint. The following test works without any condition on the gaps.

\begin{theorem}[Ordered counts]\label{thm:counts}
For a word $W$ let $N_i(t)$ be the number of turns of $i$ through time $t$. With $k=(b_j-h)_+$ the exact worst defect on $i\to j$ in $\mathcal R_R$ is
\begin{equation}\label{eq:ratio}
 k-b_i+(R-1)\max_{0\le t\le m}\bigl(\min\{N_j(t),k\}-N_i(t)\bigr).
\end{equation}
There is a universal order with given counts $(b_i)$ if and only if on every edge, writing its counts as $x\le y$,
\begin{equation}\label{eq:gap}
           y-x\le h \qquad\text{and}\qquad
                  (x\le h\ \text{or}\ y-x\ge D).
\end{equation}
A single construction realises all the allowed comparisons simultaneously.
\end{theorem}
\begin{proof}
For each value threshold above one, take the last turn of a surviving target good reaching it. Every earlier own pick also reaches it. Thus the excess count above this threshold is at most the maximum in \eqref{eq:ratio}, including zero when no survivor reaches it. Integrate over thresholds and add the baseline $k-b_i$. For equality take a common chronological ranking, with value $R$ through a maximising time and one thereafter.

The baseline forces the upper gap bound. When both counts exceed $h$, the later starter has maximum at least one against the earlier. The most slack either direction can have in the baseline is $h+y-x$, so $R-1\le h+y-x$ is necessary.

For sufficiency, in round $r$ list the agents with $b_i\ge r$ by increasing final count, breaking ties by a fixed order. The smaller-count agent picked first in every shared round, so can match every survivor of the larger one since $y-h\le x$. In the opposite direction the maximum in \eqref{eq:ratio} is at most one, and is zero if $x\le h$. Otherwise the baseline is $-h-(y-x)$, which covers $R-1$ by \eqref{eq:gap}. The argument includes tied counts.
\end{proof}

\subsection{Unbounded lengths and circular colourings}
If $D=0$, balancing the counts to within one achieves every length on every graph. For $D>0$, a \emph{$(p,q)$-colouring} assigns residues modulo $p$ so that the ordinary difference in absolute value between adjacent representatives in $0,\ldots,p-1$ belongs to $[q,p-q]$ \cite{Zhu}.

\begin{corollary}\label{cor:circular}
For $1\le D\le h$ there are arbitrarily long universal orders exactly when some connected component admits an $(h+D,D)$-colouring. For $D>h$ arbitrarily long orders exist exactly when there is an isolate.
\end{corollary}
\begin{proof}
Along a sequence of unbounded lengths, some vertex has unbounded count on a subsequence. The upper gap bound propagates high counts through its component. Eventually all its counts exceed $h$, and adjacent counts differ in absolute value by $D$ through $h$. Reducing modulo $h+D$ gives the colouring. Conversely take nonnegative representatives on such a component, increase them by an arbitrarily large common integer and put zero elsewhere. Apply Theorem~\ref{thm:counts}. When $D>h$ no edge can have two high ends.
\end{proof}

At $h=1$ the three regimes are particularly simple. Every length works up to $R=2$. On complete graphs this follows from the modified round robin of \cite[Theorem 4.4]{mnw}. For $2<R\le3$ unboundedness is equivalent to having a bipartite component. For $R>3$ only an isolate permits unbounded lengths. Even in the middle regime there may be gaps. On $C_5$ the attainable lengths are $0,\ldots,7,9$. Some edge must have equal counts, necessarily both at most one. Hence the counts in cyclic order are bounded by $(1,1,2,3,2)$. A three forces two neighbouring twos and two ones. Without a three the twos are independent. The all-ones vector with zero, one or two independent increments achieves lengths five through seven.

On $K_n$ with $n\ge3$, $h=1$ and $R>2$, no three counts can all exceed one, since they would be distinct integers within one of each other. Thus some count is at most one, the largest is at most two, and only one agent can have two. This proves the claimed maximum $n+1$. For example, at $R=11/4$ five agents can safely divide 30 goods under concavity by \eqref{eq:equalratio}, but only six if the ratio is all that is known.

\section{Changing the assumptions on values and information}\label{sec:other}
Here all valuations are normalised at the empty set and monotone under inclusion. Each agent has a fixed ranking of the single goods, with ties refined in advance, and always picks the highest remaining good.

\subsection{Two different length bounds}
Say that preferences respect \emph{matching} if an injection of $Y$ into $X$ that weakly improves each good according to the ranking implies $V(X)\ge V(Y)$. We call such preferences responsive. They include all additive utilities consistent with the ranking, and also the value of the best good or the sum of the best $a$ goods. A weighted coverage valuation assigns each good a set of features with nonnegative weights. A bundle has the weight of the union of its features.

\begin{theorem}\label{thm:monotone}
For $h\ge1$ the following criteria characterise universal words.
\begin{enumerate}[label=(\roman*)]
\item For all responsive preferences, equivalently for all nonnegative additive utilities, require on every arc $i\to j$
\begin{equation}\label{eq:match}
       p_i(r)<p_j(r)\qquad(1\le r\le b_j-h),
\end{equation}
including the existence of these own turns.
\item For all monotone values, equivalently for all weighted coverage values, every nonisolated agent $j$ must have $b_j\le h+1$. If $b_j=h+1$, every neighbour must start before $j$.
\end{enumerate}
Without isolates, the possible lengths are all integers from zero through $h(n+\alpha(G))$ in (i) and $hn+\alpha(G)$ in (ii). At $h=1$ the two criteria specify exactly the same words.
\end{theorem}
\begin{proof}
For (i), match the $r$th surviving target in turn order to own pick $r$. It was available at that pick. For necessity, if the inequality fails give value one to all goods through turn $p_j(r)$ and zero to the rest, using a common chronological ranking. The target can keep $r$ such goods and the observer has fewer. At $h=1$ this is the argument of \cite[Proposition 4.6]{FD}.

For (ii), the stated condition leaves at most one survivor. When there is one, the observer's first pick was at least as valuable as that survivor, and enlarging her bundle cannot hurt. The earlier start is necessary by the one-good additive witness in (i). It remains to rule out two survivors. Suppose $b_j\ge h+2$ on an edge. Make all agents other than $i$ rank their assigned goods first in turn order. Give two target goods disjoint sets of features, each of total weight one to $i$, and let all her own goods cover the same set of weight $3/2$. All remaining goods have no features. She takes her own goods in preference to either target, but their union is worth at most $3/2$, and the two targets can both survive.

For the length statements, agents above $h$ form an independent set since two adjacent such agents would each have to start first. In (i) each has at most $2h$ goods since its neighbours have at most $h$. In (ii) it has at most $h+1$. To attain every length above $hn$, give each agent $h$ turns, placing all agents outside a maximum independent set first. Distribute the extras within the set up to the appropriate bound. Shorter lengths are immediate. For $h=1$ criterion (i) reduces to the start condition in (ii).
\end{proof}
In particular the EFX guarantee for all monotone values uses only sincere first picks.

By Theorem~\ref{thm:worlds} the convex rules $\D$ have the same lengths as (i) for every $h$, and the same universal words for $h=1$. At $h=2$ six goods separate the three domains. The word $\word{iijjjj}$ satisfies (i) but not (ii). The word $\word{ijjijj}$ violates \eqref{eq:match} at $r=2$, yet it passes on $\D$. The heights on $i\to j$ are $-1,0,1,0,0,0$, with nonpositive prefix sums, and the reverse target is exhausted.

The class $\C_1$ also extends beyond additive values. Let $B_i(g)$ be the positive Borda level of good $g$ for agent $i$, and write $L_a(X)=\sum_{g\in X}\min\{B_i(g),a\}$ for $1\le a\le m$. Require only that $V_i(X)\ge V_i(Y)$ whenever $L_a(X)\ge L_a(Y)$ for every $a$. This domain has exactly the universal words of $\C_1$, for every graph and budget. Indeed, each $L_a$ belongs to it, and these functions generate the additive comparisons of $\C_1$ by Theorem~\ref{thm:cut}. For example, $\sum_{g\in X} B_i(g)+\lambda_i|X|^2$ with $\lambda_i>0$ has complementary goods.

\subsection{Menus chosen after rankings are known}\label{sec:menus}
Changing the quantifiers creates a further distinction. A menu is a list of words of the same length that is fixed in advance. It succeeds if for every profile at least one of its words gives an EFX allocation. The following example isolates the effect of knowing the rankings from that of knowing the scores. Two orders can suffice for a fixed rule and fail together after the same strictly increasing transformation is applied to every agent's scores.

\begin{theorem}[Two words on $C_5$]\label{thm:c5}
Let $W=\word{3541235211244}$ and $W'=\word{5423214511353}$. For every positive-Borda profile at least one of them gives an EFX allocation along the cycle $1\,2\,3\,4\,5$.
\end{theorem}
By \cite[Proposition 4.14]{FL} and \cite{MZ} no single word of length 13 is universal on $C_5$. Ma and Zhang \cite{MZ} also show that the least size of a successful menu is between two and five, and that it is two if four agents have the same three favourite goods. By the theorem it is two in general.
\begin{proof}
The largest positive-Borda defects, given by \eqref{eq:D} at $u=0$, are
\[
\begin{array}{c|rrrrr|rrrrr}
 &\multicolumn{5}{c|}{W}&\multicolumn{5}{c}{W'}\\
 i&1&2&3&4&5&1&2&3&4&5\\ \hline
 i\to i+1&1&-5&-2&-1&-2&-4&-2&-1&0&-4\\
 i+1\to i&0&-2&-1&-2&-6&-4&-1&-2&-9&3
\end{array}
\qquad\text{(indices modulo five)}.
\]
Thus only $1\to2$ can fail in $W$ and only $1\to5$ in $W'$. Write $g_t$ and $g'_t$ for the goods taken at turn $t$ of the two runs. All levels below are those of agent 1.

Suppose that $W$ fails. Agent 1 picks at turns $4,9,10$ and agent 2 at $5,8,11$. Let $p,q,r$ be the levels of $g_4,g_9,g_{10}$. Since a pick beats every later good, $q\ge5$ and $r\ge4$. The two best goods of agent 2 have total level at most $(p-1)+(p-2)$. Failure requires at least $p+q+r+1$, so $13\ge p\ge q+r+4\ge13$. Hence $p=13$, and the two best goods of agent 2 have levels 12 and 11. Every good that agents 3, 4 and 5 hold in this run has level at most 10.

Let $\tau$ be the favourite good of agent 5. In $W$ only agent 3 picks before her, so $\tau$ is held by agent 3 or agent 5 and has level at most 10. In $W'$ agent 5 starts, takes $\tau$, and picks again at turns 8 and 12. Agent 1 picks at turns $6,9,10$. Let $P$ be the level of $g'_6$. Then agent 1 has at least $P+5+4$. Of the two goods that agent 5 keeps, one may be $\tau$. The other was taken after turn 6, so together they are worth at most $10+(P-1)$. If $\tau$ is not kept, the other two are worth less than $g'_6$ and $g'_{10}$, respectively. So $1\to5$ passes and $W'$ succeeds.
\end{proof}

The menu does not survive a concave transformation. Let all agents use the strictly increasing concave function
\[
                         f(x)=10\min\{x,11\}+x
\]
of the levels. Let agents 2, 3 and 5 rank the goods $1,2,\ldots,13$ in this order. Let agent 1 have the ranking $1,6,3,8,2,4,5,7,9,\ldots,13$ and agent 4 the ranking $1,2,4,3,5,\ldots,13$. In both runs agent 1 receives the goods $6,9,10$, worth $f(12)+f(5)+f(4)=221$ to her. In $W$ agent 2 receives $3,8,11$ and keeps $3,8$, worth $f(11)+f(10)=231$. In $W'$ agent 5 receives $1,8,12$ and keeps $1,8$, worth $f(13)+f(10)=233$.

\section{Further questions}
\question{Does a singleton become unavoidable?}
For $n\ge4$ fix a nonzero convex rule ending in zero on $K_n$. Must every universal word longer than $2n$ have a singleton? Theorem~\ref{thm:boundary} settles the first two lengths. Example~\ref{ex:beyond} explains the restriction on $n$.

\question{How much do unequal bundles save?}
For fixed $n$ and $\theta$, does the minimum budget on $K_n$ for $\ct$, divided by $\sqrt{m/n}$, converge? Can distributing the extra turns among the rounds improve on $\kappa_n$ from Theorem~\ref{thm:unequal}?

\question{How much do rankings reveal?}
Can two words cover $C_5$ at 13 goods throughout $\C_1$? Only the displayed menu has been ruled out. On $K_n$ the existence of a successful menu for positive Borda at every length is the sincere-picking question in \cite{FD}.

\begin{appendices}
\section{Why zero at the bottom rules out long drafts}\label{app:standard}
We finish Theorem~\ref{thm:standard}. Suppose that an order on $K_n$, $n\ge3$, works for standard Borda at $m>2n$. We show directly that no such word exists. The argument uses a bound on late picks, followed by a bound on the number of outsiders the final two agents can afford. No list of universal orders for small $n$ is needed.

\parhead{Two inequalities}
Write $i_r=p_i(r)$, $p=b_i$, and let $I_{a,t}$ count the pairs $(u,v)$ with $u\le a$, $v\le t$ and $j_v<i_u$. The top-block argument of \cite[Section 6]{FD} gives
\begin{align}
 \sum_{u=r}^p i_u &\le (p-r)m+r^2-2I_{r-1,r}
 &&(j_r<i_r,\ b_j>r),\label{eq:shortlate}\\
 d(m-1)+2I_{p,p+d}&\le p^2+2pd+\tbinom d2
 &&(b_j\ge p+d+1,\ d\ge1).\label{eq:shortgap}
\end{align}
In the first case move the first $r-1$ own goods and $r$ targets to the top in turn order, keeping the later own ranks. In the second move all $p$ own goods and $p+d$ targets there. With own goods first in each block, summing $m-t$ gives the displayed bounds without the inversion terms. Each inversion costs two. In the first case, if $b_j>p$, a useful bound independent of $m$
\begin{equation}\label{eq:shortdom}
                        i_r\le r^2+(p-r)^2
\end{equation}
follows from the same first block. Put $q=p-r$ and keep the $r$th own good at rank $i_r$. Leave all goods originally before it ahead of it. Immediately below it put the remaining own goods and those of the first $p$ targets still outstanding, in turn order. For $1\le u\le q$, own good $r+u$ has rank at least $i_r+u$, while target $r+u$ has rank at most $i_r+q+u$, even if it already preceded $i_r$. The last $q$ own goods thus gain at most $q^2$ over these targets. The first block and good $i_r$ cost at least $i_r-r^2$, proving the bound. Lemma~\ref{lem:order} permits these placements.

\parhead{Pairs and triples}
An empty bundle loses to a pair, and a singleton loses to a triple by \eqref{eq:shortgap}. Suppose first that all sizes are two or three. The latest second pick is at least $2n$ and must belong to a triple, since a pair picking second after a triple's second turn would have to do so by turn 4 by \eqref{eq:shortlate}.

A unique triple must take the last two turns. Their scores sum to one, so its first turn must be by turn 2 to compete with the best good of an earlier pair. But then the last starter is a pair owner and \eqref{eq:shortdom} at $r=1$ requires her to start by turn 2 as well. With two or more triples, apply \eqref{eq:shortlate} at $r=2$ from the latest second picker to another triple. We get $4n+1\le m+4\le3n+4$, forcing $n=3,m=9$.

Equality forces turns $6,7$ for the last agent to pick twice and, by the inversion term, the earliest first turn. The next latest second pick is at least 5. The same bound towards the remaining agent forces turns $5,8$ and the earlier first turn of those two. The last starter therefore has turns $u,v,9$ with $u\ge3,v\le4$. Against the owner of $1,6,7$ she can rank good 1 first and good 6 immediately after her own second pick, preserving her own ranks. Her defect is $8+(8-v)-(9-u)-(9-v)=u-2>0$.

\parhead{A pair facing four or more goods}
By \eqref{eq:shortgap} the only possibilities are sizes $(2,2,4)$ and $(2,3,4)$. Each pair must finish before the larger owner $z$ starts, since even one inversion violates the bound. In the first case the last four goods total only six against a best good worth seven. In the second, the latest second pick is at least 6. It belongs to $z$ by \eqref{eq:shortdom} applied to the triple. Against that triple, \eqref{eq:shortlate} gives $z_2+z_3+z_4\le22$. Thus $z_2=6,z_3=7$. The first five slots contain the pair, the first two turns of the triple and $z_1$, so the triple finishes at 8 or 9. Applying \eqref{eq:shortlate} from the triple at $r=3$ forces zero inversions. Its first two picks, like both picks of the pair, precede $z_1$. The four turns of $z$ are then worth at most ten, whereas the triple's first two goods can be ranked first and second, worth fifteen.

\parhead{The final interval}
It remains to consider minimum size at least three with some size at least four. For two owners $x,z$ let $H(t)$ be the number of retained $z$ turns less the number of $x$ turns through time $t$, retaining all but the last $z$. An outsider at $g$ can gain $\max_{t\ge g}H(t)-H(g)$ by moving later in the ranking of $x$. Call the sum of this gain and the reverse gain its charge. By Lemma~\ref{lem:order} the maxima can be attained together in each direction. Adding the two comparisons cancels the chronological totals, so the sum of charges is at most the sum of the two final scores. A next pair turn that is nonfinal costs at least one. This is the pair budget of \cite[Corollary 2.8]{FD} with the bottom score reduced by one.

Let $z^r$ be the final run and let $x$ pick immediately before it. If $r\ge3$, each outsider costs at least $r-2$. Indeed compare the height just before that last $x$ with its value just before the last $z$. Up to the former cut the reverse height equals $-H$. The budget is $r$, so at most $r/(r-2)\le3$ goods lie outside this pair. Hence $n=3$, $r=3$ and the third owner has three goods.

For $r\le2$, take the longest block of distinct owners other than $z$ immediately before the run. Denote its length by $L$. The turn preceding the block belongs to $z$ or to a member $w$ of the block. In the former case choose any member as $w$. Put $a$ equal to the number of block turns after $w$. Against $w,z$ every earlier outsider costs at least one, since the preceding turn is nonfinal. The $a$ later outsiders each cost at least $r-1$ from the run. The budget is $a+r$. Including the $L-1$ outsiders in the block gives
\[
 3(n-2)\le m-b_w-b_z\le L-1+r+(2-r)a\le 2n-3 .
\]
Thus $n=3$, the minimum size is three, $L=2$ and $m\ge10$. Write $y$ for the third agent besides $x,z$. The word ends in $yxz^r$.

\parhead{The three endings}
If $r=1$, the budget of $x,z$ is one. Both penultimate turns precede $y_2$, as otherwise the first two $y$ turns would each cost one. If $b_y=3$ then $y_2\ge m-3$ and $y_3=m-2$, violating \eqref{eq:shortlate} at $r=2$. If $b_y\ge4$, one of $x,z$ is a triple and finishes after $y_3$. By \eqref{eq:shortlate} this must happen by turn 9. Thus $z$ cannot be a triple, and if $x$ is one then $m\ge11$ and $x_3=m-1>9$.

If $r=2$, the last two scores of $z$ sum to one. A triple is impossible for $z$ by \eqref{eq:shortlate} at index 2. If $b_z=4$, another size of at least four would give $2m-1\le m+9$ at index 3, impossible for $m\ge11$. With two triples the latest second pick is at least 6 and belongs to $z$ by \eqref{eq:shortdom}. But \eqref{eq:shortlate} gives $z_2\le5$. Finally, if $b_z\ge5$, \eqref{eq:shortgap} with $p=3,d=1$ gives $2I_{3,4}\le16-m\le5$. A triple finishing after $z_3$ would contribute at least three inversions. Yet one of $x,y$ is a triple and $z_3<m-3=y_{b_y}$.

If $r=3$, $y$ has a triple and $b_z\ge5$. Indeed the last three scores total three, excluding $b_z=3$, and \eqref{eq:shortlate} at index 2 excludes $b_z=4$. Each $y$ turn has charge exactly one for $x,z$. Again $2I_{3,4}\le16-m\le5$ from a triple towards $z$, so every triple starts before $z_1$ (otherwise all three turns would create inversions). If $x$ has a triple then $H(z_1-1)\le-1$ and $H(m-1)=b_z-1-3\ge1$. The two cuts give charge at least two for $y_1$. Otherwise $b_x\ge4$ and $m\ge12$. Equation~\eqref{eq:shortgap} with $p=3,d=2$ would force $m\le12$ if $b_z\ge6$, whereas then $m\ge13$. Hence $b_z=5$. On $z\to x$ at index 3, \eqref{eq:shortlate} gives $3m-3\le2m+9-2I_{2,3}$. Thus $m=12$ and $z_1,z_2$ both precede $x_1$. Since $y_1<z_1$, its forward gain alone is at least two. This rules out the last ending. \hfill$\square$

\end{appendices}

\begin{samepage}
\pdfbookmark[1]{Use of AI}{ai}
\section*{Use of AI}
The authors used generative AI to help organise the manuscript, edit its exposition and check how the mathematical arguments depend on one another. The authors are responsible for the statements, proofs and references in the submitted article.\par\end{samepage}

\begingroup
\pdfbookmark[1]{References}{refs}
\let\originalthebibliography\thebibliography
\renewcommand{\thebibliography}[1]{%
  \originalthebibliography{#1}\small\setlength{\itemsep}{2pt}}
\bibliographystyle{plain}
\bibliography{beyond_borda_v4}

@preamble{"\providecommand{\noopsort}[1]{}"}

@inproceedings{EF2X,
  author        = {H. Akrami and R. Rezvan and M. Seddighin},
  title         = {An {EF2X} allocation protocol for restricted additive valuations},
  booktitle     = {IJCAI},
  pages         = {17--23},
  year          = {2022},
  doi           = {10.24963/ijcai.2022/3},
  note          = {\doi{10.24963/ijcai.2022/3}}
}

@article{mnw,
  author        = {G. Amanatidis and G. Birmpas and A. Filos-Ratsikas and A. Hollender and A. A. Voudouris},
  title         = {Maximum {Nash} welfare and other stories about {EFX}},
  journal       = {Theoretical Computer Science},
  volume        = {863},
  pages         = {69--85},
  year          = {2021},
  doi           = {10.1016/j.tcs.2021.02.020},
  note          = {\doi{10.1016/j.tcs.2021.02.020}}
}

@misc{FD,
  author        = {M. Anholcer and M. Bartkowiak and B. Bosek and J. Grytczuk},
  title         = {{\noopsort{a}}{How} long can a draft be fair? {Picking} orders that guarantee {EFX} for every {Borda} profile},
  year          = {2026},
  archivePrefix = {arXiv},
  eprint        = {2611.41596},
  note          = {\arx{2611.41596}}
}

@misc{FL,
  author        = {M. Anholcer and M. Bartkowiak and B. Bosek and J. Grytczuk},
  title         = {First in, last out: fair drafts along a line and in the long run},
  year          = {2026},
  archivePrefix = {arXiv},
  eprint        = {2612.02800},
  note          = {\arx{2612.02800}}
}

@article{ordinal,
  author        = {H. Aziz and S. Gaspers and S. Mackenzie and T. Walsh},
  title         = {Fair assignment of indivisible objects under ordinal preferences},
  journal       = {Artificial Intelligence},
  volume        = {227},
  pages         = {71--92},
  year          = {2015},
  doi           = {10.1016/j.artint.2015.06.002},
  note          = {\doi{10.1016/j.artint.2015.06.002}}
}

@article{EFX,
  author        = {I. Caragiannis and D. Kurokawa and H. Moulin and A. D. Procaccia and N. Shah and J. Wang},
  title         = {The unreasonable fairness of maximum {Nash} welfare},
  journal       = {ACM Transactions on Economics and Computation},
  volume        = {7},
  number        = {3},
  pages         = {article 12},
  year          = {2019},
  doi           = {10.1145/3355902},
  note          = {\doi{10.1145/3355902}}
}

@article{weighted,
  author        = {M. Chakraborty and U. Schmidt-Kraepelin and W. Suksompong},
  title         = {{Picking} sequences and monotonicity in weighted fair division},
  journal       = {Artificial Intelligence},
  volume        = {301},
  pages         = {103578},
  year          = {2021},
  doi           = {10.1016/j.artint.2021.103578},
  note          = {\doi{10.1016/j.artint.2021.103578}}
}

@misc{block,
  author        = {A. Chernulich and M. B. Yenmez},
  title         = {Who picks first? {Compensatory} fairness when equal division is impossible},
  year          = {2026},
  archivePrefix = {arXiv},
  eprint        = {2611.09685},
  note          = {\arx{2611.09685}}
}

@article{DK,
  author        = {A. Darmann and C. Klamler},
  title         = {Proportional {Borda} allocations},
  journal       = {Social Choice and Welfare},
  volume        = {47},
  pages         = {543--558},
  year          = {2016},
  doi           = {10.1007/s00355-016-0982-z},
  note          = {\doi{10.1007/s00355-016-0982-z}}
}

@misc{ordinalefx,
  author        = {A. Filos-Ratsikas and G. Kalantzis and A. A. Voudouris},
  title         = {Approximate-{EFX} allocations with ordinal and limited cardinal information},
  year          = {2026},
  archivePrefix = {arXiv},
  eprint        = {2602.08714},
  note          = {\arx{2602.08714}}
}

@misc{jandhyala,
  author        = {V. Jandhyala},
  title         = {Optimal picking orders for any number of agents under {Borda} scoring},
  howpublished  = {Zenodo},
  year          = {2026},
  doi           = {10.5281/zenodo.25331230},
  note          = {\doi{10.5281/zenodo.25331230}}
}

@misc{MZ,
  author        = {H. Ma and W. Zhang},
  title         = {No universal thirteen-turn draft on the five-cycle: a negative answer to the question of {Anholcer}, {Bartkowiak}, {Bosek} and {Grytczuk}},
  howpublished  = {Zenodo},
  year          = {2026},
  doi           = {10.5281/zenodo.25460994},
  note          = {\doi{10.5281/zenodo.25460994}}
}

@inproceedings{local,
  author        = {J. Payan and R. Sengupta and V. Viswanathan},
  title         = {Relaxations of envy-freeness over graphs: extended abstract},
  booktitle     = {AAMAS},
  pages         = {2652--2654},
  year          = {2023},
  doi           = {10.65109/XAIB7155},
  note          = {\doi{10.65109/XAIB7155}}
}

@article{DD,
  author        = {E. Segal-Halevi and A. Hassidim and H. Aziz},
  title         = {Fair allocation with diminishing differences},
  journal       = {Journal of Artificial Intelligence Research},
  volume        = {67},
  pages         = {471--507},
  year          = {2020},
  doi           = {10.1613/JAIR.1.11994},
  note          = {\doi{10.1613/JAIR.1.11994}}
}

@article{Zhu,
  author        = {X. Zhu},
  title         = {Circular chromatic number: a survey},
  journal       = {Discrete Mathematics},
  volume        = {229},
  pages         = {371--410},
  year          = {2001},
  doi           = {10.1016/S0012-365X(00)00217-X},
  note          = {\doi{10.1016/S0012-365X(00)00217-X}}
}
\endgroup

\end{document}